\documentclass[11pt,a4paper]{article}

\usepackage[margin=25mm]{geometry}
\usepackage[T1]{fontenc}
\usepackage[utf8]{inputenc}
\usepackage{lmodern}
\usepackage{amsmath,amssymb,amsthm}
\usepackage{graphicx,xcolor,booktabs,longtable,array}
\usepackage{float}
\usepackage{caption}
\usepackage[hidelinks]{hyperref}
\usepackage{microtype}
\graphicspath{{figures/}}
\DeclareGraphicsExtensions{.pdf}
\newtheorem{theorem}{Theorem}[section]
\newtheorem{conjecture}[theorem]{Conjecture}
\newtheorem{lemma}{Lemma}[section]

\theoremstyle{definition}
\newtheorem{definition}{Definition}[section]
\theoremstyle{remark}

\numberwithin{equation}{section}
\numberwithin{figure}{section}
\numberwithin{table}{section}

\newcommand{\JGT}{{J. Graph Theory}}

\newcommand{\DM}{{ Discrete Math.}}
\newcommand{\DAM}{{ Discrete Appl. Math.}}

\title{2-Quasi-bisections of Cubic Graphs with Oddness Four}

	\author { {\small Jiaying Liao\textsuperscript{1},~~Siyan Liu\textsuperscript{1}
\thanks{Corresponding author and email: syliu@btbu.edu.cn.\newline \mbox{ \ \ \ }}
}
	\\\\
	\small \it  {1.School of Mathematics and Statistics, Beijing Technology and Business University, Beijing 100048, China.}\\
}

\begin{document}
\maketitle

\begin{abstract}
A \emph{split} is a partition of the vertex set into two disjoint subsets, which we interpret as the colour classes of a black-white vertex colouring. A \emph{k-split} is a split for which every monochromatic component contains at most $k$ vertices. A $k$-split is called a \emph{$k$-bisection} when the two colour classes have equal size, and a \emph{$k$-quasi-bisection} when the sizes of the two colour classes differ by at most two.
Esperet, Mazzuoccolo and Tarsi in [J. Graph Theory. 2017] conjectured that any cubic graph admits a $2$-quasi-bisection.
In this paper, we prove this conjecture for all bridgeless cubic graphs with oddness 4.
\end{abstract}

\noindent\textbf{Keywords:} cubic graph, quasi-bisection,
vertex colouring, matching.

\section{Introduction}\label{sec:introduction}

~~~~A {\em split} is a division of the vertex set into two disjoint sets, which we regard as the two classes of a black and white colouring. A {\em $k$-split} is a split in which every monochromatic component has at most $k$ vertices. A \(2\)-split is also called a \(2\)-bisection when its two parts have the same size; it is a \(2\)-quasi-bisection when their sizes differ by at most two.

Ban and Linial~\cite{BanLinial} proposed a conjecture regarding 2-bisections of bridgeless cubic graphs.

\begin{conjecture}
\label{conj-1}
{\rm (Ban and Linial\cite{BanLinial})}
Every bridgeless cubic graph admits a $2$-bisection, except for the Petersen graph.
\end{conjecture}

Esperet,
Mazzuoccolo and Tarsi~\cite{EsperetEtAl} formulated the following
$2$-quasi-bisection conjecture for cubic graphs.

\begin{conjecture}
[\cite{EsperetEtAl}]\label{conj:quasi}
Every cubic graph admits a \(2\)-quasi-bisection.
\end{conjecture}

There are some results supporting  Conjectures~\ref{conj-1} and~\ref{conj:quasi}. Readers can refer to~\cite{Abreu-2018, Abreu-2019, Cui-2019, Cui-2020, DeVosNurse, Lixy-2026, LiuEtAl, Mattiolo-2021, Zerafa-2022}.

The {\em oddness} of a bridgeless cubic graph $G$, denoted by $\omega(G)$, is the least number of odd components among all 2-factors of $G$.
In this paper, we show that Conjecture~\ref{conj:quasi} holds for all bridgeless cubic graphs with oddness $4$.

\begin{theorem}\label{thm:main}
Every bridgeless cubic graph of oddness \(4\) admits a
\(2\)-quasi-bisection.
\end{theorem}

The organization of the paper is as follows.
In Section~\ref{sec:preliminaries}, we introduce the colouring terminology,
cite a recolouring lemma and prove the remaining reductions. The proof of Theorem~\ref{thm:main} is completed in Section 3.


\section{Preliminaries}\label{sec:preliminaries}

~~~~Throughout this paper graphs are finite and simple.
We use the notation of Bondy and Murty~\cite{BondyMurty} for terms not
defined here. A vertex $2$-colouring will always use the colours black and
white. For a colouring \(c\), let \(X_c\) and \(Y_c\) be
its black and white vertex sets. We identify \(c\) with its associated split
\((X_c,Y_c)\); when the colouring is clear, we write these sets as \(X,Y\).
For a vertex $v$, let \(N_G(v)\) be its set of neighbours.


Since every vertex of $G$ has three neighbors, we define the internal degree based on the colors of its neighbors as follows.

\begin{definition}[Internal degree]
Let $G$ be a bridgeless cubic graph, and $c$ be a vertex 2-colouring of $G$, the \emph{internal degree} of a veretx $v$ under $c$
is
\[
 d_c(v)=\bigl|\{u\in N_G(v):c(u)=c(v)\}\bigr|.
\]
We call \(v\) \emph{bad} if \(d_c(v)\ge2\), and \emph{good} otherwise.
\end{definition}

By the above definition, a bad vertex has internal degree
two or three. A vertex 2-colouring $c$ of $G$ is a 2-bisection if every vertex
is good and the two color classes have equal size.

\begin{definition}[Flip and Swap]
A \emph {flip} of a set of vertices means to interchange the colours black and white for each vertex in the set, while keeping the colours of all other vertices unchanged.
A \emph {swap} of two vertices of different colours means to exchange their colours.
\end{definition}


Swapping two vertices of different colours preserves a bisection. An alternating
path with ends of different colours has the same number of black and white
vertices; flipping it also preserves a bisection.


Following DeVos and Nurse, a split is \emph{nearly external} if at most
one vertex has more neighbours in its own part than in the other part.
Since \(G\) is cubic, this is equivalent to the associated colouring having
at most one bad vertex. The following lemma in \cite{DeVosNurse}, formulated using our terminology, which will be used throughout this paper.

\begin{lemma}{\rm(\cite{DeVosNurse})}
\label{lem:one-bad}
Let \(G\) be a bridgeless cubic graph. If \(G\) has a colouring
\(\chi_1\) whose associated split is nearly external and satisfies
\(|X_{\chi_1}|=|Y_{\chi_1}|\), then \(G\) has a colouring \(\chi_1'\)
whose associated split is a \(2\)-split and satisfies
\(\bigl||X_{\chi_1'}|-|Y_{\chi_1'}|\bigr|\le2\). In particular,
\(\chi_1'\) is a \(2\)-quasi-bisection.
\end{lemma}

\subsection{Two Opposite-Coloured Bad Vertices of Internal Degree Two}

~~~~In this subsection, we present a lemma together with its proof: if the graph $G$ contains two bad vertices of internal degree $2$, then the number of bad vertices can be reduced, and consequently $G$ admits a $2$-quasi-bisection.

\begin{lemma}\label{lem:two-degree-two}
Let \(\chi_2\) be a colouring of \(G\) whose associated split is a
bisection. Suppose that \(\chi_2\) has exactly two bad vertices of
different colours and both of internal degree two. Then \(G\) has a
\(2\)-quasi-bisection.
\end{lemma}

\begin{proof}
Let \(x\) be the black bad vertex and \(y\) the white bad vertex. Let
\[
 N_G(x)=\{p_0,x_1,x_2\},\qquad
 N_G(y)=\{y_0,y_1,y_2\},
\]
where \(p_0,y_1,y_2\) are white and \(x_1,x_2,y_0\) are black. The
vertices \(x_1,x_2,y_1,y_2\) are good and each has internal degree one.
Here and below, an index \(i\) on one of these vertices belongs to \(\{1,2\}\).
When \(x\) and \(y\) are nonadjacent, \(p_0\) and \(y_0\) are also good.

We distinguish five positions of \(x,y\): they may be adjacent; or they
may be nonadjacent and have common neighbours of both colours, of black
only, of white only, or of neither colour.

\smallskip\noindent\textit{\bf Case {I}: \(x,y\) are adjacent.}

Then \(p_0=y\) and \(y_0=x\).
Swapping \(x,y\) makes both good. Their other neighbours lose a
same-coloured neighbour, so the resulting colouring is a \(2\)-bisection.

For the next three cases, swapping \(x,y\) makes both vertices good.
Among their other neighbours, only \(y_0\) and \(p_0\) can gain a
same-coloured neighbour. If \(y_0\) is adjacent to \(x\), it loses the
black neighbour \(x\) and gains the black neighbour \(y\), so its internal
degree is unchanged. Similarly, if \(p_0\) is adjacent to \(y\), its
internal degree is unchanged.

\smallskip\noindent\textit{\bf Case {II}: \(x,y\) are nonadjacent and have common neighbours of both colours.}

The black common neighbour is \(y_0\), and the white common neighbour is
\(p_0\). After swapping \(x,y\), both \(y_0\) and \(p_0\) retain their
internal degrees. Every vertex is therefore good, and the resulting
bisection is a \(2\)-bisection.

\smallskip\noindent\textit{\bf Case {III}: \(x,y\) are nonadjacent and have black common neighbours but no white common neighbour.}

The black common neighbour is \(y_0\), whose internal degree is unchanged
by the swap. The only vertex that can become bad is \(p_0\). If \(d_{\chi_2}(p_0)=0\), the result is a \(2\)-bisection. If \(d_{\chi_2}(p_0)=1\), the resulting bisection has exactly one bad vertex, and Lemma~\ref{lem:one-bad} gives a \(2\)-quasi-bisection.

\smallskip\noindent\textit{\bf Case {IV}: \(x,y\) are nonadjacent and have white common neighbours but no black common neighbour.}

The white common neighbour is \(p_0\), whose internal degree is unchanged
by the swap. The only vertex that can become bad is \(y_0\). If \(d_{\chi_2}(y_0)=0\), the result is a \(2\)-bisection; if \(d_{\chi_2}(y_0)=1\), it has exactly one bad vertex, so Lemma~\ref{lem:one-bad} gives a \(2\)-quasi-bisection.

\smallskip\noindent\textit{\bf Case {\em V}:} It remains to consider the fifth position: \(x,y\) are nonadjacent and
have no common neighbour. Consequently \(N_G(x)\cap N_G(y)=\varnothing\).
Starting at \(x\), take the edge to \(p_0\) and continue along edges
joining vertices of different colours. At each new vertex, test the following
four stopping conditions and stop as soon as at least one holds:
\begin{description}
 \item[Condition 1.] Its internal degree is zero.
 \item[Condition 2.] It is adjacent to an earlier vertex of the path other
 than its immediate predecessor.
 \item[Condition 3.] It is adjacent to \(x_1\) or \(x_2\).
 \item[Condition 4.] It is adjacent to one of \(y_0,y_1,y_2\).
\end{description}
All four conditions are tested at the current vertex, and more than one may
hold. We first show that the construction must stop.

Suppose, for a contradiction, that none of the four conditions ever holds.
The first vertex \(p_0\) is not in \(N_G(y)\), since \(x,y\) have no
common neighbour. At any later step, the construction cannot first reach a
vertex of \(N_G(y)\): its predecessor would already satisfy condition 4.
It cannot reach \(y\) either, since \(x,y\) are nonadjacent and any later
step to \(y\) would first reach a neighbour of \(y\). Similarly, it cannot
reach \(x_1\) or \(x_2\): the first vertex \(p_0\) is different from
both, and at a later step the predecessor would satisfy condition 3.

Thus every reached vertex other than \(x\) is good. Because condition 1
does not hold, each such vertex has internal degree one. Its edge to the
predecessor is bichromatic, and, since \(G\) is cubic, it has exactly one
other bichromatic edge. The other end of that edge cannot be an earlier
vertex of the path; otherwise condition 2 would hold at the current
vertex. We can therefore continue to a new vertex at every step. This
would give a path with infinitely many distinct vertices, contradicting the
finiteness of \(G\).

Hence at least one of the four conditions holds after finitely many steps.
Let \(\varphi\) be the first vertex where the construction stops.
Write the path at its first stop as
\[
 \mathcal R=(x,p_0,\ldots,p_{k-1}),\qquad p_{k-1}=\varphi,\quad k\ge1.
\]
Here \(k\) is the number of edges, and \(\varphi_x\) is the predecessor
of \(\varphi\): it is \(x\) when \(k=1\) and \(p_{k-2}\) when \(k\ge2\).
For vertices \(\alpha,\beta\) in that order on \(\mathcal R\), write
\(\alpha\mathcal R\beta\) for their subpath, including both ends.
When \(k=1\), the path is simply \((x,p_0)\). Every visited vertex before
the stop, apart from \(x\), has internal degree one. The stopping vertex
\(\varphi\) is not in \(N_G(y)\): the first vertex \(p_0\) is not in
\(N_G(y)\), and reaching a neighbour of \(y\) later would have triggered
Condition 4 at its predecessor. It is not \(y\), since reaching \(y\)
would first require reaching a vertex of \(N_G(y)\). Similarly,
\(\varphi\notin\{x_1,x_2\}\): the first vertex \(p_0\) is different
from both, and reaching either later would have triggered Condition 3 at
the preceding vertex. The construction does not revisit \(x\), so
\(\varphi\) is good.

Because \(\varphi\) is the first stopping vertex, the path
\(x\mathcal R\varphi_x\) has no chords: a chord would have made its later
endpoint satisfy Condition 2 earlier. No vertex of this path belongs to or
is adjacent to \(N_G(y)\), since Condition 4 would have stopped the path
earlier; for \(x\), this follows from the absence of common neighbours.
Similarly, neither \(x_1\) nor \(x_2\) has a neighbour on this path other
than \(x\), by Condition 3.

If \(\varphi\) has an earlier path neighbour other than \(\varphi_x\),
it cannot be \(x\): if \(\varphi=p_0\), then \(x\) is the predecessor;
otherwise an edge \(x\varphi\) would place \(\varphi\) in \(\{x_1,x_2\}\),
which the stopping rule excludes. It must therefore be a vertex \(p_j\)
with \(0\le j\le k-3\). The two path
neighbours of \(p_j\) have the opposite colour, so its third neighbour
\(\varphi\) has its colour: \(p_j\) is good and has internal degree one.
There cannot be two such earlier neighbours, since \(\varphi\) is good.
The alternating path \(p_j\mathcal R\varphi\) and the edge \(p_j\varphi\)
form an odd cycle, which need not be a triangle.

We now list the combinations of conditions that hold at the first stop.
Condition 2 gives an earlier neighbour \(p_j\) of the same colour as
\(\varphi\), so it excludes condition 1. If conditions 3 and 4 both hold,
\(\varphi\) is white because it is adjacent to a black \(x_i\), which
already has the black neighbour \(x\). It cannot be adjacent to \(y_1\)
or \(y_2\), since either white vertex is already adjacent to \(y\) and is
good. Therefore its neighbour in \(N_G(y)\) is \(y_0\). The three
neighbours \(\varphi_x,x_i,y_0\) are distinct and black, so
\(d_{\chi_2}(\varphi)=0\): condition 1 holds. Consequently 234 is
impossible. The stopping conditions that hold form one of the following sets:
\[
  \{1\},\ \{2\},\ \{3\},\ \{4\},\ \{1,3\},\ \{1,4\},\ \{1,3,4\},\ \{2,3\},\ \{2,4\}.
\]
Each set contains exactly the numbers of the stopping conditions that hold at \(\varphi\). We consider the nine sets below.

Consider flipping all vertices of \(x\mathcal R\varphi_x\).
Every vertex of this path becomes good. Indeed, its vertices lose their
original same-coloured neighbours outside the path; only \(\varphi_x\)
gains a same-coloured neighbour, namely \(\varphi\). If \(\varphi_x=x\),
the same conclusion holds by checking the neighbours of \(x\) directly.
Every originally good vertex outside the path, except possibly \(\varphi\),
remains good: all edges from the path to such vertices were monochromatic
and become bichromatic. By the stopping rule, \(y\) and its neighbours
retain their internal degrees.

At \(\varphi\), the edge to \(\varphi_x\) becomes monochromatic. If
\(\varphi\) has an earlier path neighbour, that edge becomes bichromatic,
so its internal degree is unchanged. If it has no earlier path neighbour,
its internal degree increases by one. We use these observations in the
following recolourings.

Suppose \(\varphi\) is white and either has internal degree zero or is
adjacent to an earlier path vertex. Swap \(x,y\). If \(\varphi\ne p_0\),
also flip \(p_0\mathcal R\varphi_x\). As \(\varphi\) is white, \(k\)
is odd; here \(k\ge3\), so the segment has differently coloured ends.
Thus both operations preserve the bisection. If \(\varphi=p_0\), omit the
path flip. Together these operations flip the vertices of
\(x\mathcal R\varphi_x\) and the vertex \(y\).
In either case \(\varphi\) becomes good. The vertex \(y\) is good after
the swap; \(y_1,y_2\) lose a same-coloured neighbour, while \(y_0\)
gains one. Thus only \(y_0\) can be bad, and its new internal degree is
\(d_{\chi_2}(y_0)+1\).

We now discuss each of the nine stopping sets separately. When
\(\varphi=p_0\), the path flip \(p_0\mathcal R\varphi_x\) is omitted.

\begin{enumerate}
\setlength{\itemsep}{0.7em}
\item \textit{Stopping set \(\{1\}\).} If \(\varphi\) is black, flip \(x\mathcal R\varphi_x\). This preserves the bisection. Condition 1 holds, so its original internal degree is zero; the flip makes \(\varphi\) good. The vertex \(y\) is the only bad vertex. Lemma~\ref{lem:one-bad} gives a \(2\)-quasi-bisection.

If \(\varphi\) is white, Condition 1 gives \(d_{\chi_2}(\varphi)=0\). Swap \(x,y\); if \(\varphi\ne p_0\), also flip \(p_0\mathcal R\varphi_x\). The bisection is preserved. The path calculation above shows that every vertex is good except possibly \(y_0\). If \(d_{\chi_2}(y_0)=0\), the result is a \(2\)-bisection. If \(d_{\chi_2}(y_0)=1\), \(y_0\) is the only bad vertex, and Lemma~\ref{lem:one-bad} gives a \(2\)-quasi-bisection.

\item \textit{Stopping set \(\{2\}\).} If \(\varphi\) is black, flip \(x\mathcal R\varphi_x\). This preserves the bisection. Condition 2 holds, so \(\varphi\) loses an earlier same-coloured neighbour and gains \(\varphi_x\); it remains good. The vertex \(y\) is the only bad vertex. Lemma~\ref{lem:one-bad} gives a \(2\)-quasi-bisection.

If \(\varphi\) is white, By Condition 2, \(\varphi\) has an earlier path neighbour. Swap \(x,y\); if \(\varphi\ne p_0\), also flip \(p_0\mathcal R\varphi_x\). The bisection is preserved. The path calculation above shows that every vertex is good except possibly \(y_0\). If \(d_{\chi_2}(y_0)=0\), the result is a \(2\)-bisection. If \(d_{\chi_2}(y_0)=1\), \(y_0\) is the only bad vertex, and Lemma~\ref{lem:one-bad} gives a \(2\)-quasi-bisection.

\item \textit{Stopping set \(\{3\}\).} The vertex \(\varphi\) is white and, because Condition 1 does not hold, has internal degree one. Its only black neighbour apart from its predecessor is \(x_i\). Flip all of \(\mathcal R\). This neighbour loses \(x\) as a black neighbour and gains \(\varphi\), so it remains good. Only \(y\) is bad; Lemma~\ref{lem:one-bad} gives a \(2\)-quasi-bisection.

\item \textit{Stopping set \(\{4\}\).} If \(\varphi\) is black, flip \(x\mathcal R\varphi_x\). Now \(\varphi\) is a black bad vertex with internal degree two and shares a neighbour with the white bad vertex \(y\). Swap \(\varphi,y\). By Cases II--IV, this gives a \(2\)-bisection if they have common neighbours of both colours; otherwise at most one bad vertex remains, and Lemma~\ref{lem:one-bad} gives a \(2\)-quasi-bisection.

If \(\varphi\) is white, Condition 1 does not hold, so \(\varphi\) has internal degree one. Its only black neighbour apart from its predecessor is therefore the vertex \(y_0\) specified by Condition 4. Flip all of \(\mathcal R\). If \(d_{\chi_2}(y_0)=0\), only \(y\) is bad, so Lemma~\ref{lem:one-bad} gives a \(2\)-quasi-bisection. If \(d_{\chi_2}(y_0)=1\), the only bad vertices are \(y,y_0\); swapping them gives a \(2\)-bisection by Case I.

\item \textit{Stopping set \(\{1,3\}\).} Since \(\varphi\) is adjacent to \(x_i\), it is white; Condition 1 gives \(d_{\chi_2}(\varphi)=0\). Swap \(x,y\); if \(\varphi\ne p_0\), also flip \(p_0\mathcal R\varphi_x\). The bisection is preserved. The path calculation above shows that every vertex is good except possibly \(y_0\). If \(d_{\chi_2}(y_0)=0\), the result is a \(2\)-bisection. If \(d_{\chi_2}(y_0)=1\), \(y_0\) is the only bad vertex, and Lemma~\ref{lem:one-bad} gives a \(2\)-quasi-bisection.

\item \textit{Stopping set \(\{1,4\}\).} If \(\varphi\) is black, flip \(x\mathcal R\varphi_x\). This preserves the bisection. Condition 1 holds, so its original internal degree is zero; the flip makes \(\varphi\) good. The vertex \(y\) is the only bad vertex. Lemma~\ref{lem:one-bad} gives a \(2\)-quasi-bisection.

If \(\varphi\) is white, Condition 1 gives \(d_{\chi_2}(\varphi)=0\). Swap \(x,y\); if \(\varphi\ne p_0\), also flip \(p_0\mathcal R\varphi_x\). The bisection is preserved. The path calculation above shows that every vertex is good except possibly \(y_0\). If \(d_{\chi_2}(y_0)=0\), the result is a \(2\)-bisection. If \(d_{\chi_2}(y_0)=1\), \(y_0\) is the only bad vertex, and Lemma~\ref{lem:one-bad} gives a \(2\)-quasi-bisection.

\item \textit{Stopping set \(\{1,3,4\}\).} Conditions 3 and 4 make \(\varphi\) white, and its internal degree is zero. Swap \(x,y\); if \(\varphi\ne p_0\), also flip \(p_0\mathcal R\varphi_x\). The bisection is preserved. The path calculation above shows that every vertex is good except possibly \(y_0\). If \(d_{\chi_2}(y_0)=0\), the result is a \(2\)-bisection. If \(d_{\chi_2}(y_0)=1\), \(y_0\) is the only bad vertex, and Lemma~\ref{lem:one-bad} gives a \(2\)-quasi-bisection.

\item \textit{Stopping set \(\{2,3\}\).} The vertex \(\varphi\) is white because it is adjacent to \(x_i\); by Condition 2 it has an earlier path neighbour. Swap \(x,y\); if \(\varphi\ne p_0\), also flip \(p_0\mathcal R\varphi_x\). The bisection is preserved. The path calculation above shows that every vertex is good except possibly \(y_0\). If \(d_{\chi_2}(y_0)=0\), the result is a \(2\)-bisection. If \(d_{\chi_2}(y_0)=1\), \(y_0\) is the only bad vertex, and Lemma~\ref{lem:one-bad} gives a \(2\)-quasi-bisection.

\item \textit{Stopping set \(\{2,4\}\).} If \(\varphi\) is black, flip \(x\mathcal R\varphi_x\). This preserves the bisection. Condition 2 holds, so \(\varphi\) loses an earlier same-coloured neighbour and gains \(\varphi_x\); it remains good. The vertex \(y\) is the only bad vertex. Lemma~\ref{lem:one-bad} gives a \(2\)-quasi-bisection.

If \(\varphi\) is white, By Condition 2, \(\varphi\) has an earlier path neighbour. Swap \(x,y\); if \(\varphi\ne p_0\), also flip \(p_0\mathcal R\varphi_x\). The bisection is preserved. The path calculation above shows that every vertex is good except possibly \(y_0\). If \(d_{\chi_2}(y_0)=0\), the result is a \(2\)-bisection. If \(d_{\chi_2}(y_0)=1\), \(y_0\) is the only bad vertex, and Lemma~\ref{lem:one-bad} gives a \(2\)-quasi-bisection.
\end{enumerate}
\end{proof}

\subsection{Two bad vertices of different colours}

~~~~Furthermore, we proceed to show that if $G$ contains two bad vertices of distinct colours, with no requirement on their internal degrees, then $G$ also admits a 2-quasi-bisection, as stated in the lemma below.

\begin{lemma}\label{lem:opposite}
If \(G\) has a colouring whose associated split is a bisection and
which has at most one bad vertex of each colour, then \(G\) has a
\(2\)-quasi-bisection.
\end{lemma}

\begin{proof}
Let \(\chi_3\) be such a bisection. If it has at most one bad vertex,
Lemma~\ref{lem:one-bad} applies. Otherwise, let \(x',y'\) be the black and white bad
vertices. Their internal degrees are each two or three. When both degrees
are two, Lemma~\ref{lem:two-degree-two} applies.

Suppose \(d_{\chi_3}(x')=3\) and \(d_{\chi_3}(y')=2\). The vertices
\(x',y'\) are nonadjacent, since all neighbours of \(x'\) are black.
Let \(y'_0\) be the unique black neighbour of \(y'\), and swap \(x',y'\).
The colouring remains a bisection, and both original bad vertices become
good. The only vertex that can become bad is \(y'_0\); hence the new
bisection has at most one bad vertex. By Lemma~\ref{lem:one-bad}, \(G\)
has a \(2\)-quasi-bisection. The case \(d_{\chi_3}(x')=2\) and
\(d_{\chi_3}(y')=3\) follows similarly.

Finally, if both internal degrees are three, \(x',y'\) are nonadjacent.
Swapping them makes both good, and every neighbour loses a same-coloured
edge. Thus the resulting colouring is a \(2\)-bisection.
\end{proof}

\section{Proof of the Main Theorem}\label{sec:oddness-four}

~~~~We organize the proof into several subsections as follows. We first introduce the definitions required for the proof in Section~{sec:factor-definitions}. In Sections~\ref{sec:two-paths} and~\ref{sec:first-aux}, we construct two special paths. In Section~\ref{sec:component-colours}, we assign colourings to the paths \(P, Q\) and certain even cycles; the resulting spanning subgraph is denoted by $H$. Section~\ref{sec:cycle-exchange} contains the key step of the proof of the main theorem: we perform edge adjustments to construct a new graph and recolour some of its subgraphs. Finally, in Section~\ref{sec:completion}, we assemble the preceding arguments to complete the proof of the main theorem.

\subsection{Definitions and notation}\label{sec:factor-definitions}

We first introduce some definitions used in this section.

\begin{definition}[Factor neighbours and holes]
Let $G$ be a bridgeless cubic graph and $F$ be a 2-factor of $G$.

$(1)$ Each edge in $F$ is called a \emph{factor edge}.
The two neighbours of a vertex on its factor circuit are its \emph{factor
neighbours}.

$(2)$ For a matching of the 2-factor $F$, an uncovered vertex is a called a \emph{hole}.
\end{definition}

Put \(M=E(G)\setminus E(F)\), then every vertex is incident with two edges of
\(F\) and one edge of \(M\).

\begin{definition}[Auxiliary graphs]
The corresponding \emph{auxiliary graph} has vertex set \(V(G)\) and edge set consisting of $M$ together with the selected factor edges. A proper $2$-colouring of this auxiliary graph assigns distinct colours to the two vertices of each of its edges.
\end{definition}

\begin{definition}[Protected holes]
Under a proper 2-colouring of an auxiliary graph, a hole is
\emph{protected} if at least one of its two factor neighbours has the
opposite colour.
\end{definition}

The edges of
\(G\) outside the auxiliary graph may be monochromatic.
A hole is protected
if and only if it is good in \(G\).

\subsection{The initial path}\label{sec:first-aux}

~~~~Since \(\omega(G)=4\), Then the 2-factor \(F\) has exactly four odd
cycles. Choose one of them, call it \(C\), and choose a vertex \(\widehat u\)
on \(C\) as its hole. On \(C\), pair the remaining vertices consecutively
with factor edges, and on each even factor cycle choose a perfect matching.
On the other odd cycles no hole is designated yet, and all their vertices
are temporarily left unmatched. Let \(N_0\) consist of the selected factor
edges and put \(H_0=(V(G),M\cup N_0)\). Thus those unmatched vertices are
holes relative to \(N_0\), although no final hole has yet been designated
on their cycles.

Starting at \(\widehat u\), follow the path component of \(H_0\). The
vertex \(\widehat u\) has degree one in \(H_0\); all other vertices on \(C\)
and on the even factor cycles have degree two, while every vertex on the
other odd factor cycles has degree one. Consequently the path ends at a
vertex on another odd factor cycle. Call that vertex \(v\), call its cycle
\(D\), and denote the path from \(\widehat u\) to \(v\) by \(P_0\).
Thus \(D\) is the first odd factor cycle other than \(C\) reached from
\(\widehat u\), and \(v\) will be its hole.

\subsection{Choosing the paths \texorpdfstring{\(P\) and \(Q\)}{P and Q}}\label{sec:two-paths}

~~~~Let \(u\) be the last vertex of \(C\) on \(P_0\) before \(v\). The
subpath from \(u\) to \(v\) has no internal vertex on an odd factor cycle.
Its first and last edges belong to \(M\), including when it has only one
edge. Choose the factor matchings on \(C,D\) with holes \(u,v\),
respectively. The subpath remains in the resulting auxiliary graph and is
one of its path components.

Call the two remaining odd factor cycles \(C'\) and \(D'\). Choose any
vertex \(\widehat u'\) of \(C'\) as its hole and pair its remaining
vertices consecutively. Leave the factor edges of \(D'\) unchosen for now,
and retain the chosen matchings on \(C,D\) and the even cycles. In the
auxiliary graph formed by these edges and \(M\), follow the path starting at
\(\widehat u'\). It cannot end at \(u\) or \(v\), which already belong
to the path component just obtained. Every other degree-one vertex lies on
\(D'\). Therefore the path reaches \(D'\); write \(v'\) for its first
vertex on \(D'\) and \(Q_0\) for the path from \(\widehat u'\) to
\(v'\). The path \(Q_0\) may meet \(C\) or \(D\).

Let \(u'\) be the last vertex of \(C'\) on \(Q_0\) before \(v'\).
Choose the factor matchings on \(C',D'\) with holes \(u',v'\), respectively,
and leave the matchings on \(C,D\) and the even cycles unchanged. Let
\(N\) be the resulting factor matching and put \(H=(V(G),M\cup N)\). Finally, let
\(P\) be the subpath of \(P_0\) from \(u\) to \(v\), and let \(Q\) be
the subpath of \(Q_0\) from \(u'\) to \(v'\).

The internal vertices of \(P\) avoid all four odd factor cycles. The
internal vertices of \(Q\) avoid \(C',D'\), although they may lie on
\(C,D\). In each path, the first and last edges belong to \(M\). Thus all
edges of \(Q\) remain in \(H\); its ends have degree one and its internal
vertices have degree two, so \(Q\) is a component of \(H\). The changes on
\(C',D'\) do not affect \(P\), which is also a path component. In
particular, \(P,Q\) are vertex-disjoint. Edges of \(G\) between them may
still exist and must be counted when evaluating internal degrees.

The four holes \(u,v,u',v'\) are the degree-one vertices of \(H\); every
other vertex has degree two. Hence \(P,Q\) are its only path components and
every other component is a cycle. Along each component, edges of \(M\) and
\(N\) alternate. Each path starts and ends with an \(M\)-edge and therefore
has odd length; each cycle has even length. A proper 2-colouring of the
components is a bisection, because every edge of the perfect matching \(M\)
has ends of opposite colours. Every non-hole is good in \(G\). Flipping an
entire component preserves both the proper colouring of \(H\) and the
bisection; the statuses of holes in other components may nevertheless change
through edges of \(G\) outside \(H\).

For a vertex \(w\), write \(N_F(w)\) for its set of factor neighbours.
The two factor neighbours of \(u\) on \(C\) are denoted by \(u_1,u_2\),
and those of \(v\) on \(D\) by \(v_1,v_2\). Likewise, \(u'_1,u'_2\)
are the factor neighbours of \(u'\) on \(C'\), and \(v'_1,v'_2\) are
those of \(v'\) on \(D'\). Within each pair, the subscripts 1 and 2
are assigned arbitrarily. Define \(S\) and \(T\) to be the sets of
factor neighbours of the ends of \(P\) and \(Q\), respectively:
\[
 \begin{aligned}
 N_F(u)&=\{u_1,u_2\}, & N_F(v)&=\{v_1,v_2\},\\
 N_F(u')&=\{u'_1,u'_2\}, & N_F(v')&=\{v'_1,v'_2\},
 \end{aligned}
 \qquad
 S=\{u_1,u_2,v_1,v_2\},\quad
 T=\{u'_1,u'_2,v'_1,v'_2\}.
\]

The eight vertices are distinct because the four holes lie on four distinct
simple factor cycles.
The internal vertices of \(P\) avoid \(C,D\), and its other end is on a
different factor cycle; hence \(S\cap V(P)=\varnothing\).  Similarly,
\(T\cap V(Q)=\varnothing\).  More specifically, \(P\) avoids \(C',D'\),
and \(Q\) meets them only at \(u',v'\).  Thus
\[
 \bigl(V(C')\cup V(D')\bigr)\setminus\{u',v'\}
 \subseteq V(H)\setminus\bigl(V(P)\cup V(Q)\bigr).
\]

The set on the left is nonempty.  All vertices outside \(P,Q\) lie on cycle
components of \(H\), so \(H\) has at least one auxiliary even cycle and
every vertex of \(T\) lies on such a cycle.  The vertices of \(S\) lie either
on \(Q\) or on auxiliary cycle components.  In particular, some or all of
\(S\) may lie on \(Q\); these vertices are outside \(P\), so this does not
conflict with \(V(P)\cap V(Q)=\varnothing\).

The following lemma applies to auxiliary graphs built from a 2-factor,
regardless of the number of odd factor cycles.

\begin{lemma}[Protecting the ends of an auxiliary path]\label{lem:mixed-path-ends}
Let $G$ be a bridgeless cubic graph admitting a 2-factor. Construct an auxiliary graph using a matching consisting of factor edges together with the complementary perfect matching. Suppose that an odd length path component is such that all four factor neighbours of its two vertices lie outside the path. Under a proper 2-colouring of the auxiliary graph, if these four neighbours are not monochromatic, then either retaining or flipping the colours on the path renders both vertices good. The resulting colouring is proper and remains a bisection.
\end{lemma}

\begin{proof}
We can choose one factor neighbour of each end with different colours.
Otherwise every such pair would have the same colour, forcing all four
neighbours to have the same colour. The path has odd length, so its ends
have different colours. Keep or flip it so that the first end has a
different colour from its chosen neighbour. The second end then also has a
different colour from its chosen neighbour. These neighbours lie outside
the path, so their colours have not changed. Both ends are therefore
protected and good. Flipping the path preserves properness and the sizes
of the colour classes, because the path contains equally many black and
white vertices. The original proper colouring is a bisection because every
edge of the complementary perfect matching has differently coloured ends.
\end{proof}

In our construction, the lemma applies to \(P\) and \(Q\) separately.
Since \(S\cap V(P)=\varnothing\), if \(S\) is not monochromatic, keeping
or flipping \(P\) makes \(u,v\) good. Similarly, since
\(T\cap V(Q)=\varnothing\), if \(T\) is not monochromatic, keeping or
flipping \(Q\) makes \(u',v'\) good. Both operations preserve a bisection.
Flipping \(Q\) may nevertheless change the colours of vertices of \(S\)
that lie on \(Q\).



\subsection{Choosing the colours of \texorpdfstring{\(H\)}{H}}\label{sec:component-colours}

\begin{figure}[H]
 \centering\includegraphics[width=.96\linewidth]{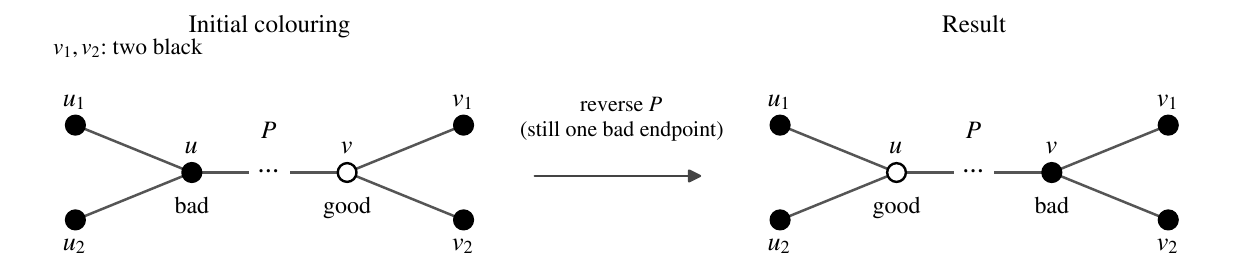}
 \caption{All four factor neighbours are black. Flipping \(P\) exchanges
 the bad and good ends; the internal vertices of \(P\) are omitted.}
 \label{fig:same-colour-neighbours}
\end{figure}

~~~~Fix a proper 2-colouring of \(H\).
If the four factor neighbours of an odd path all have one colour,
exactly one end has their colour and is bad; the other end is good.
Flipping the path exchanges the bad and good ends, while the colour of the
bad end stays the same because the four neighbours lie outside the path.
For instance, in Figure~\ref{fig:same-colour-neighbours} all four neighbours
are black: before the flip \(u\) is bad and \(v\) is good, and afterwards
\(u\) is good and \(v\) is bad. The case of four white neighbours follows
similarly.

Suppose \(S\) contains both colours. By Lemma~\ref{lem:mixed-path-ends},
we can make both ends of \(P\) good by keeping or flipping \(P\). If
instead \(T\) contains both colours, apply the lemma to \(Q\). The latter
flip can change colours in \(S\), because \(S\) may meet \(Q\), but this
does not affect the conclusion: both ends of \(Q\) are good, and the ends of
\(P\) have opposite colours. In either case at most one black bad vertex
and at most one white bad vertex remain.

In either case the resulting colouring is a bisection, since every edge
of the perfect matching \(M\) joins opposite colours. Lemma~\ref{lem:opposite}
therefore gives a \(2\)-quasi-bisection.

\smallskip\noindent\textit{Both neighbour sets are monochromatic in
different colours.} Suppose first that all four vertices of \(S\) are black
and all four vertices of \(T\) are white. The ends of each odd path have
opposite colours. On \(P\), its black end is bad and its white end is
good; on \(Q\), its white end is bad and its black end is good. All
non-holes are good, so there are exactly two bad vertices, one of each
colour. Lemma~\ref{lem:opposite} gives a \(2\)-quasi-bisection. The case
where \(S\) is white and \(T\) is black follows similarly.

It remains to consider a colouring in which all vertices of \(S\cup T\) have
the same colour.  Let \(h=|S\cap V(Q)|\).  The five possible values are
\(0,1,2,3,4\).  Since \(T\cap V(Q)=\varnothing\), flipping \(Q\) leaves all
colours in \(T\) fixed and changes precisely the \(h\) vertices of \(S\) on
\(Q\).  We distinguish the following cases.
\begin{enumerate}
 \item If \(h\in\{1,2,3\}\), flipping \(Q\) gives both colours on \(S\).
 Since \(S\cap V(P)=\varnothing\), Lemma~\ref{lem:mixed-path-ends} then
 allows us to keep or flip \(P\) so that both \(u,v\) are good. The paths
 are disjoint, so this does not recolour the ends of \(Q\), which have
 opposite colours. Every non-hole is good; thus at most one black and one
 white bad vertex remain. Lemma~\ref{lem:opposite} gives a
 \(2\)-quasi-bisection.
 \item If \(h=4\), flipping \(Q\) changes the common colour of all four
 vertices of \(S\) and leaves \(T\) unchanged. The two sets are therefore
 monochromatic in different colours. By the preceding case and
 Lemma~\ref{lem:opposite}, \(G\) has a \(2\)-quasi-bisection.
 \item If \(h=0\), all eight vertices of \(S\cup T\) lie on auxiliary even
 cycles.  If they lie on more than one such component, flip one component
 containing some but not all of them.  The resulting eight vertices are not
 all the same colour.  Either \(S\) or \(T\) is then mixed, or the two sets
 are monochromatic with opposite colours; one of the preceding arguments
 applies.
\end{enumerate}

The only remaining configuration has all eight vertices in one auxiliary
even cycle \(Z\), with the same colour.  They lie in one bipartition class of
\(Z\), so the distance between any two along either arc of \(Z\) is even.
They are distinct, hence \(|V(Z)|\ge16\).  We now change the factor matching
in this configuration.  An auxiliary even cycle exists before this reduction;
the conclusion that all eight vertices lie on the \emph{same} cycle uses the
additional colour and component argument above.

\subsection{Exchanges on the common cycle}\label{sec:cycle-exchange}

~~~~Choose one factor neighbour of each endpoint and denote the choices by
\[
 A\in N_F(u),\qquad a\in N_F(v),\qquad
 B\in N_F(u'),\qquad b\in N_F(v').
\]
These four vertices lie on \(Z\) and have the same colour in its alternating
colouring.  Direct \(Z\) so that the edge entering each of them belongs to
\(N\).  This is possible because their pairwise distances on \(Z\) are even
and the edge types alternate.  Denote their predecessors in this direction by
\(A^*,a^*,B^*,b^*\), respectively.  For example, \(A^*A\in N\), while
\(uA\in E(F)\) and \(u\) is a hole.  Deleting \(A^*A\) and adding \(uA\)
therefore moves the hole on \(C\) from \(u\) to \(A^*\).  The same operation
is available at \(a,B,b\).  Operations at two different chosen vertices below
occur on distinct factor cycles, so their deleted and inserted edges do not
conflict.

For distinct vertices \(s,t\) in \(\{A,a,B,b\}\), let \(s^*,t^*\)
denote their respective predecessors on the directed cycle \(Z\). Let
\(L_{st}\) be the directed subpath of \(Z\) from \(s\) to \(t^*\),
including both ends. Removing
\(s^*s,t^*t\) leaves precisely the two vertex-disjoint paths \(L_{st}\) and
\(L_{ts}\).  Since \(s,t\) have the same colour on the original even cycle,
both directed \(s\)-to-\(t\) arcs have even length; deleting their last edges
shows that \(L_{st}\) and \(L_{ts}\) have odd length.  Any chosen vertex on
\(L_{st}\) has the same colour as \(s\) in a proper colouring of that path;
similarly, a chosen vertex on \(L_{ts}\) has the same colour as \(t\).

Begin reading the chosen vertices at \(A\) in the selected direction. The
vertex \(a\) occurs before both \(B,b\), between them, or after both.
In each position either \(B\) or \(b\) may come first. Exactly one of the
six orders occurs. In the corresponding case below, define the new factor
matching \(N_3\), and put \(H_3=(V(G),M\cup N_3)\). The construction
gives two path components, denoted by \(P',Q'\). We write \(c_3\) for a
proper 2-colouring of \(H_3\), chosen as specified in that case. In the
path expressions, an arrow labelled by a path means that the path is
traversed from the tail to the head; a dash denotes a single edge.

\begin{figure}[H]
 \centering\includegraphics[width=.88\linewidth]{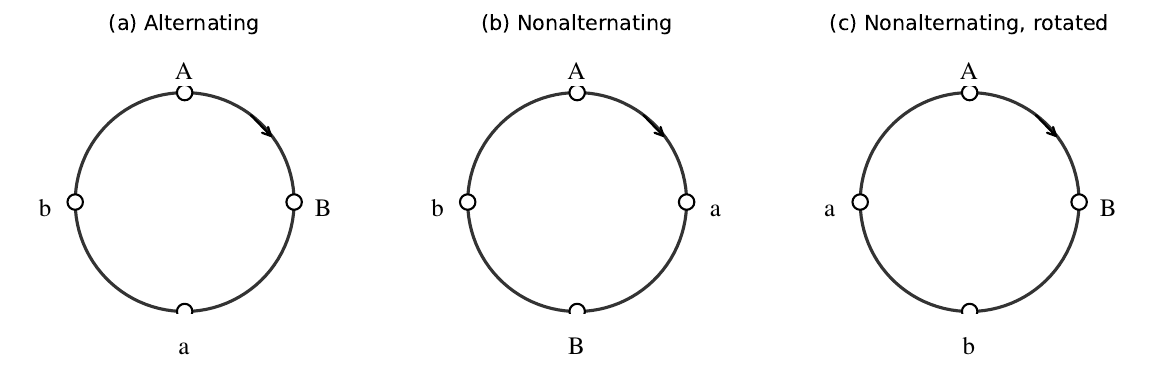}
 \caption{The three representative orders of the selected vertices on
 \(Z\), read from \(A\) in the indicated direction.}
 \label{fig:cyclic-patterns}
\end{figure}

Figure~\ref{fig:cyclic-patterns} displays one order for each of the three
cases below. In each case the other order, obtained by placing \(B,b\) in
the opposite order, is also handled in the text.

\smallskip\noindent\textit{\bf Case 1: \(A,B,a,b\) or \(A,b,a,B\).}

Set
\[
 N_3=(N\setminus\{A^*A,a^*a\})\cup\{uA,va\}.
\]
The two path components are
\[
 P'=a^*\xleftarrow{L_{Aa}}A-u\xrightarrow{P}v-a
       \xrightarrow{L_{aA}}A^*,\qquad Q'=Q.
\]

\begin{figure}[!ht]
 \centering\includegraphics[width=.94\linewidth]{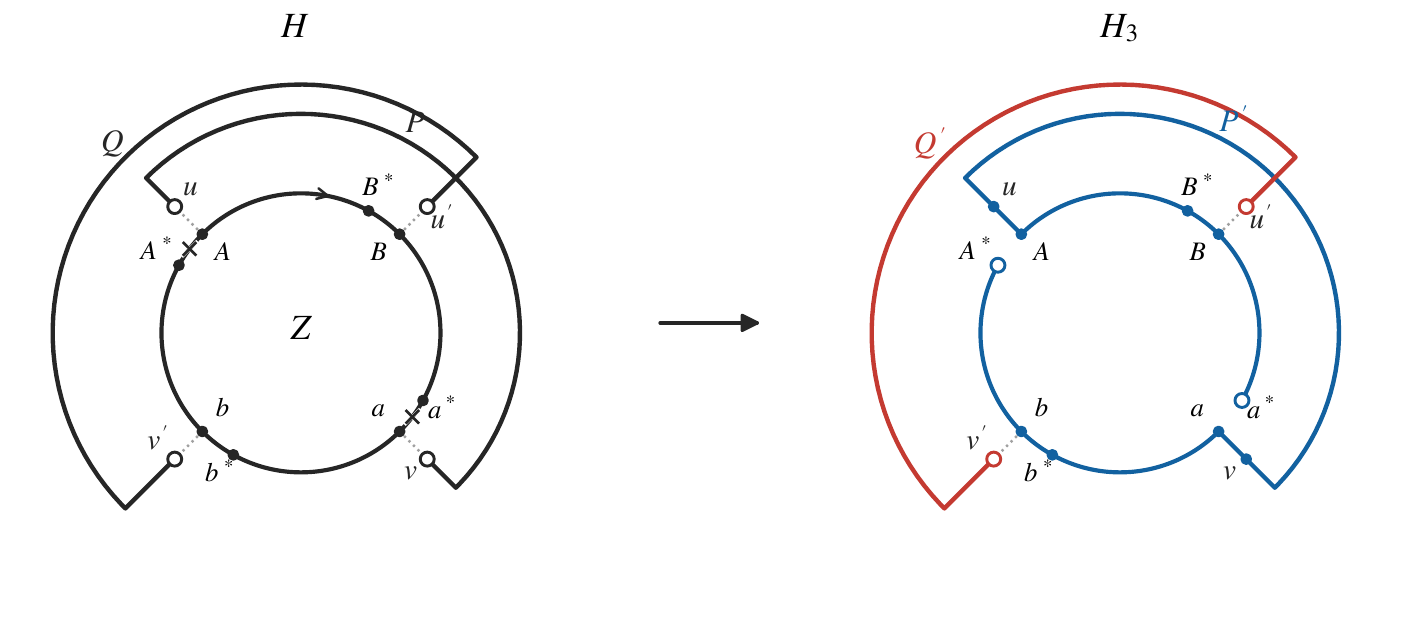}
 \caption{The order \(A,B,a,b\).  Crosses in \(H\) mark deleted edges;
 the blue and red curves in \(H_3\) distinguish the two new path components.
 Dotted edges are factor edges outside the displayed auxiliary graph.  Curves
 representing old paths and arcs may contain further vertices.}
\label{Fig-33}
\end{figure}

The two \(L\)-paths partition \(V(Z)\), and \(Z,P,Q\) are distinct
components of \(H\) (see Figure~\ref{Fig-33}); hence the displayed paths have no repeated vertex.
The length of \(P'\) is \(|E(P)|+|E(Z)|\), which is odd, and \(Q'\) is odd.
The distance from \(A\) to \(a\) on \(P'\) is \(|E(P)|+2\), also odd.
Either order places \(B,b\) on different \(L\)-paths. In every proper
colouring of \(P'\), they have different colours. Both lie on \(P'\),
outside \(Q'\); choose the colouring of \(Q'\) so that \(u'\) has the
opposite colour to \(B\). The ends \(u',v'\) have opposite colours, so
\(v'\) also has a factor neighbour of the opposite colour. In the resulting
colouring \(c_3\), the vertices \(u',v'\) are protected holes of different
colours.

\smallskip\noindent\textit{Case 2: \(A,a,B,b\) or \(A,a,b,B\).}

\begin{figure}[!ht]
 \centering\includegraphics[width=.94\linewidth]{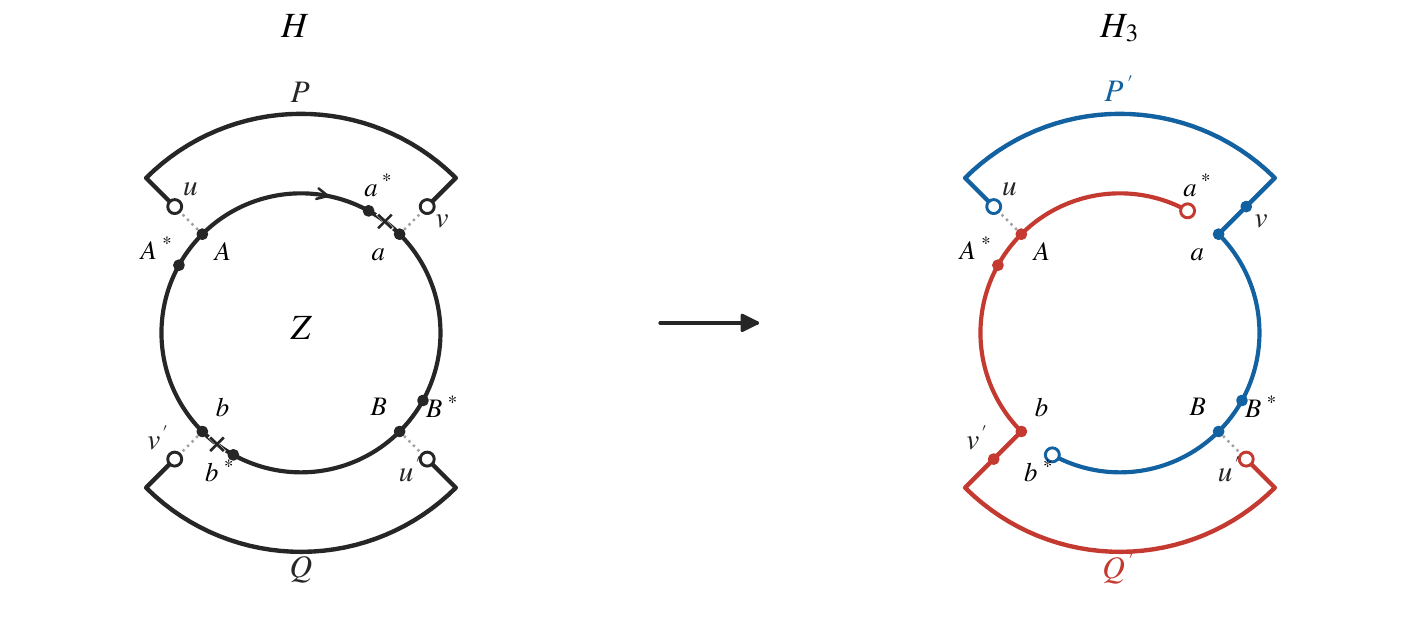}
 \caption{The order \(A,a,B,b\).  The marked edges are replaced by \(va\)
 and \(v'b\); blue and red distinguish the two new path components.}
 \label{Fig-34}
\end{figure}

For the order \(A,a,B,b\), set
\[
 N_3=(N\setminus\{a^*a,b^*b\})\cup\{va,v'b\}.
\]
Now the two path components are
\[
 P'=u\xrightarrow{P}v-a\xrightarrow{L_{ab}}b^*,\qquad
 Q'=u'\xrightarrow{Q}v'-b\xrightarrow{L_{ba}}a^*.
\]
The two arcs partition \(Z\), while \(P,Q,Z\) are pairwise vertex-disjoint (see Figure~\ref{Fig-34}).
Thus the displayed paths are vertex-disjoint. Their lengths are
\(|E(P)|+1+|E(L_{ab})|\) and \(|E(Q)|+1+|E(L_{ba})|\), both odd.
The vertices \(a,b\) are in different components, so choose their colours to
be opposite.  The order puts \(B\) on \(L_{ab}\) and \(A\) on \(L_{ba}\).
Because the distances from \(u\) to \(a\) and from \(u'\) to \(b\) are
even,
\[
 c_3(u)=c_3(a)\ne c_3(b)=c_3(A),\qquad
 c_3(u')=c_3(b)\ne c_3(a)=c_3(B).
\]
Thus \(u,u'\) are protected holes of different colours.

For the order \(A,a,b,B\), instead set
\[
 N_3=(N\setminus\{a^*a,B^*B\})\cup\{va,u'B\}.
\]
The two path components are
\[
 P'=u\xrightarrow{P}v-a\xrightarrow{L_{aB}}B^*,\qquad
 Q'=v'\xleftarrow{Q}u'-B\xrightarrow{L_{Ba}}a^*.
\]
Similarly, these paths are disjoint and odd. Choose their colours so that
\(a,B\) are opposite. The order puts \(b\) on \(L_{aB}\) and \(A\) on
\(L_{Ba}\), and the same parity calculation gives
\[
 c_3(u)=c_3(a)\ne c_3(B)=c_3(A),\qquad
 c_3(v')=c_3(B)\ne c_3(a)=c_3(b).
\]
Thus \(u,v'\) are protected holes of different colours.

\smallskip\noindent\textit{Case 3: \(A,B,b,a\) or \(A,b,B,a\).}

\begin{figure}[H]
 \centering\includegraphics[width=.94\linewidth]{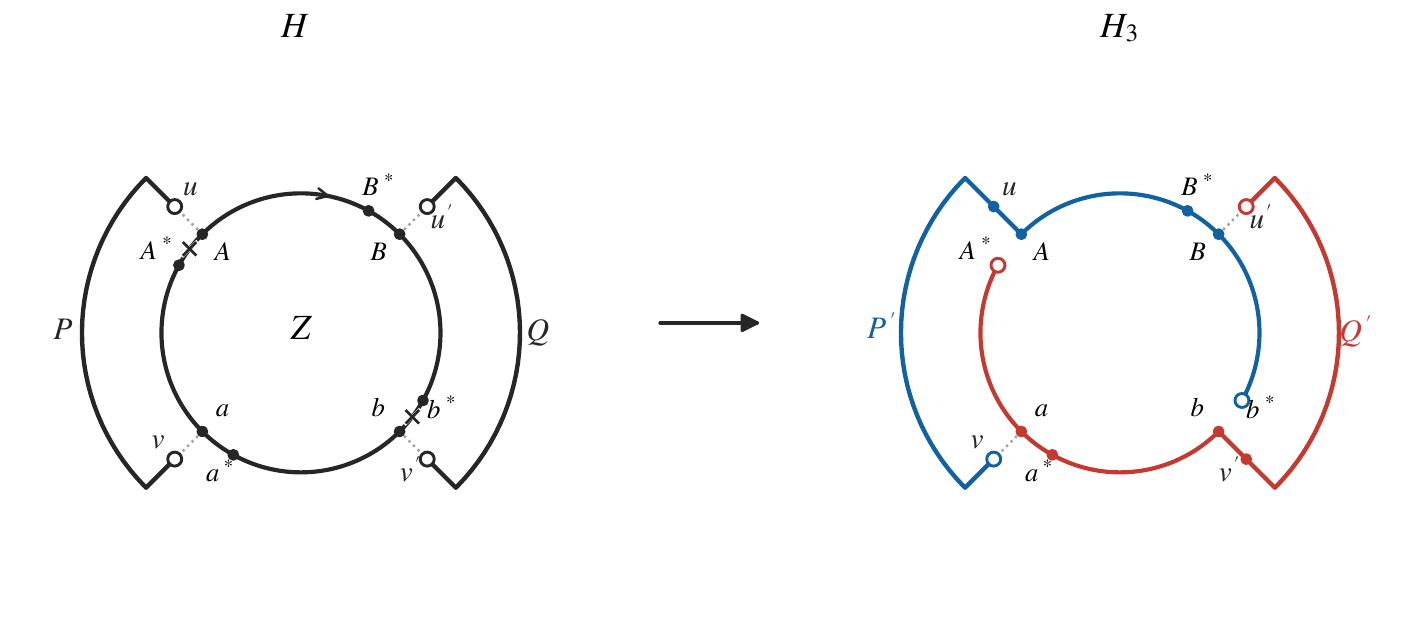}
 \caption{The order \(A,B,b,a\).  The marked edges are replaced by \(uA\)
 and \(v'b\); blue and red distinguish the two new path components.}
 \label{Fig-35}
\end{figure}

For the order \(A,B,b,a\), set
\[
 N_3=(N\setminus\{A^*A,b^*b\})\cup\{uA,v'b\}.
\]
The two path components are
\[
 P'=v\xleftarrow{P}u-A\xrightarrow{L_{Ab}}b^*,\qquad
 Q'=u'\xrightarrow{Q}v'-b\xrightarrow{L_{bA}}A^*.
\]
As in Case 2, the two paths are vertex-disjoint and odd in length (see Figure~\ref{Fig-35}).  The
vertices \(A,b\) belong to different components; choose their colours to be
opposite.  Here \(B\) lies on \(L_{Ab}\) and \(a\) on \(L_{bA}\).  The
distances from \(v\) to \(A\) and from \(u'\) to \(b\) are even, giving
\[
 c_3(v)=c_3(A)\ne c_3(b)=c_3(a),\qquad
 c_3(u')=c_3(b)\ne c_3(A)=c_3(B).
\]
Consequently \(v,u'\) are protected holes of different colours.

For the order \(A,b,B,a\), instead set
\[
 N_3=(N\setminus\{A^*A,B^*B\})\cup\{uA,u'B\}.
\]
The two path components are
\[
 P'=v\xleftarrow{P}u-A\xrightarrow{L_{AB}}B^*,\qquad
 Q'=v'\xleftarrow{Q}u'-B\xrightarrow{L_{BA}}A^*.
\]
Similarly, these paths are disjoint and odd. Choose their colours so that
\(A,B\) are opposite. Now \(b\) lies on \(L_{AB}\) and \(a\) on
\(L_{BA}\), giving
\[
 c_3(v)=c_3(A)\ne c_3(B)=c_3(a),\qquad
 c_3(v')=c_3(B)\ne c_3(A)=c_3(b).
\]
Consequently \(v,v'\) are protected holes of different colours.

Each exchange leaves a matching on \(F\) with one hole on each odd factor
cycle and covers the even factor cycles.  Thus the component and colouring
properties established for the auxiliary graphs continue to hold in \(H_3\).
In particular, every non-hole has two bichromatic auxiliary edges and is good
in \(G\).  This remains true in the presence of chords of factor cycles or of
\(Z\), and of edges between the displayed paths: these are edges of \(G\),
but no vertex has more than its one remaining incident edge available to be
monochromatic.  For a hole, both factor neighbours must still be counted; the
protected holes identified above each have at least one such neighbour of the
opposite colour.

\subsection{Completion}\label{sec:completion}

~~~~In \(H\), either the component-colour cases give a bisection with at most
one bad vertex of each colour, or the common-cycle configuration remains.
In the latter configuration, the three exchanges give two protected holes
of opposite colours in \(H_3\).  The four holes consist of the ends of two
odd paths, so two are black and two are white.  All other vertices are good;
after protecting one hole of each colour, at most one black bad vertex and at
most one white bad vertex remain.

In either case, the colouring is a bisection: each edge of the perfect matching \(M\) has differently coloured ends. Apply Lemma~\ref{lem:opposite} to obtain a 2-quasi-bisection. This proves Theorem~\ref{thm:main}.

\section*{Acknowledgments}

~~~~This work was supported by the National Natural Science Foundation of China (grant Nos. 12401444 and 12671397).

\medskip

\noindent\textbf{Use of AI tools.} We developed the mathematical ideas and proof strategy. AI tools were used to turn our handwritten sketches into digital figures, polish the language of the manuscript, and assist with the formalization and verification in Lean. We ran the Lean proof locally, and it checked successfully.

%


%

\end{document}